\documentclass[11pt]{article}
\usepackage[numbers,sort&compress]{natbib}
\usepackage{enumerate}
\usepackage{tikz}
\usepackage{pgfplots}
\usepackage{amscd}
\usepackage{amsmath}
\usepackage{latexsym}
\usepackage{amsfonts}
\usepackage{amssymb}
\usepackage{amsthm}
\usepackage{verbatim}
\usepackage{mathrsfs}
\usepackage{enumerate}
\usepackage{hyperref}

\theoremstyle{plain}\newtheorem{definition}{Definition}[section]
\theoremstyle{definition}\newtheorem{theorem}{Theorem}[section]
\theoremstyle{plain}
\theoremstyle{plain}
\theoremstyle{plain}\newtheorem{prop}[theorem]{Proposition}
\theoremstyle{remark}
\theoremstyle{definition}
\usepackage{xcolor}

\newcommand{\norm}[1]{\left\|#1\right\|}
\newcommand{\Div}{\mathrm{div}\,}
\newcommand{\B}{\Big}

\newcommand{\R}{\mathbb{R}}
\newcommand{\be}{\begin{equation}}
\newcommand{\ee}{\end{equation}}
\newcommand{\ba}{\begin{aligned}}
	\newcommand{\ea}{\end{aligned}}

\newcommand{\f}{\frac}

\newcommand{\ben}{\begin{enumerate}}
	\newcommand{\een}{\end{enumerate}}

\newcommand{\Rmnum}[1]{\expandafter\@slowromancap\romannumeral #1@}

\allowdisplaybreaks

\numberwithin{equation}{section}
\begin{document}
	%%%%%%%%%%%%%%%%%%%%%%%%%%%%%%%%%%%%%%%%%%%%%%%%%%%%%%%%%%%%%%%%%%%%%%%%%%%%%%%%%%%%%%%%%%%%%%%%%%%%
	\title{Energy
identity of weak solutions in the Navier-Stokes equations  via the pressure  }
		\author{Yanqing Wang\footnote{ Department of Mathematics and Information Science, Zhengzhou University of Light Industry, Zhengzhou, Henan  450002,  P. R. China Email: wangyanqing20056@gmail.com},\; ~~
Wei Wei\footnote{School of Mathematics and Center for Nonlinear Studies, Northwest University, Xi'an, Shaanxi 710127,
P. R. China Email: ww5998198@126.com  }
~~and~~ Yulin Ye\footnote{  School of Mathematics and Statistics,
Henan University,
Kaifeng, 475004,
P. R. China Email: ylye@vip.henu.edu.cn   }}
 \date{}
 \maketitle

\begin{abstract}
By means of the renormalized method   for   energy conservation recently introduced by Demmel and Wiedemann in \cite{[DW]}, we derived the energy conservation class of weak solutions to the Navier-Stokes equations via the pressure, which is an improvement of the famous Shinbrot \cite{[Shinbrot]} and  Beir\~ao da Veiga-Yang \cite{[BY]} energy identity class. The weak (1,1) inequality is applied.
\end{abstract}
	\section{Introduction}
	\label{intro}
	\setcounter{section}{1}\setcounter{equation}{0}
The motion of the incompressible fluid in $\mathbb{R}^3$ is governed by
  the following non-stationary Navier-Stokes equations
\be\label{NS}\left\{\ba
&u_{t}- \Delta u+u\cdot \nabla u+ \nabla \Pi =0, ~~\text{in}~~~~\mathbb{R}^{3}\times(0,\,T), \\
&\text{div}\, u=0~~~~~~~~~~~~~~~~~~~~~~~~~~~~\text{in}~~~~\mathbb{R}^{3}\times(0,\,T), \\
&u|_{t=0}=u_{0}(x)~~~~~~~~~~~~~~~~~~~~~~\text{on} ~~~~ \mathbb{R}^{3}\times\{t=0\}.
\ea\right.\ee
 Here the unknown vector $u=(u_{1},u_{2},u_{3})$   represents the  velocity  of the fluid and the
scalar function $\Pi$  stands for the pressure of the flow, respectively.
The  initial data   $u_{0}(x)$ satisfies  the divergence-free condition.

Formally,   any smooth solution of the 3D classical incompressible Navier-Stokes equations \eqref{NS} satisfies the energy equality
\be\label{EI0}
 \|u(t)\|_{L^{2}(\mathbb{R}^{3})}^{2}+2 \int_{0}^{t}\|\nabla u\|_{L^{2}(\mathbb{R}^{3})}^{2}ds= \|u_0\|_{L^{2}(\mathbb{R}^{3})}^{2}.
 \ee
 The global finite energy weak solutions with initial data in  $L^{2}(\mathbb{R}^{3})$  were constructed by Leray \cite{[Leray1]}
   and
Hopf \cite{[Hopf]}. However, the
Leray-Hopf weak solutions
  meet the energy inequality
 $$
 \|u(t)\|_{L^{2}(\mathbb{R}^{3})}^{2}+2 \int_{0}^{t}\|\nabla u\|_{L^{2}(\mathbb{R}^{3})}^{2}ds\leq \|u_0\|_{L^{2}(\mathbb{R}^{3})}^{2},
 $$
 rather than the energy equality \eqref{EI0}.
Consequently, a natural question is that what is the minimal regularity of weak solutions to ensure the energy balance law \eqref{EI0}.
Starting from Lions's work~\cite{[Lions]}, the study of the validity of
the energy identity of weak solutions to the Navier--Stokes equations
has attracted much attention (see~\cite{[BY],[BY2],[BY24],[Kukavica],[LS],[Shvydkoy],[Zhang],
[Taniuchi],
[BC],[BKR],[BCS],[Berselli],[CL],[Galdi],[Galdi1],[WWY]}
and the references therein). It is closely related to Onsager's
conjecture on the critical regularity for energy conservation by weak
solutions of the Euler equations( see~\cite{[CCFS],[CET],[DLS13],[DLS09],[Eyink],[GKN],[GR],[Isett]}).
Roughly speaking, the energy conservation criteria in terms of the
velocity in Lebesgue spaces are
\[
 u\in L^p(0,T;L^q(\mathbb R^3))\quad\text{with}\quad
 \begin{cases}
   {2}/{p}+ {2}/{q}=1, & q\ge 4,\\[4pt]
   {1}/{p}+ {3}/{q}=1, & 3<q\le 4.
 \end{cases}
\]
These criteria are due to Shinbrot~\cite{[Shinbrot]} and Beir\~ao da Veiga
and Yang~\cite{[BY]} (see also \cite{[Taniuchi]}), respectively. Berselli and
Chiodaroli~\cite{[BC]} observed that
the gradient of the velocity also guarantees  the energy inequality of weak solutions.
Indeed, Berselli and
Chiodaroli~\cite{[BC]}, Beir\~ao da Veiga and
Yang~\cite{[BY2]}, and Zhang~\cite{[Zhang]} derived the following
sufficient conditions for weak solutions to conserve energy in terms of
the gradient of the velocity in Lebesgue spaces:
\[
 \nabla u\in L^p(0,T;L^q(\mathbb R^3))\quad\text{with}\quad
 \begin{cases}
   {1}/{p}+ {3}/{q}=2, &  3/2<q< 9/5,\\[5pt]
    {1}/{p}+ {6}/{5q}=1, &  9/5\le q<\infty .
 \end{cases}
\]
% 第二支原作“9/5≤q”，此处明确只述有限 q；作者姓名据 WWY2 (1.4)、(1.6)--(1.8) 补全。

% 本段原稿仅有“It is well-known that Lady...”。按 WWY2 第 2 页补全，
% 余下措辞无法从手稿确定。

However, limited work has been done on energy conservation criteria
based on the pressure $\Pi$ in the Navier--Stokes equations. In this
direction, Kukavica~\cite{[Kukavica]} proved that a weak solution
satisfies the energy equality if the pressure is locally square
integrable. Roughly speaking, Kukavica's work means that
$\Pi\in L^2(0,T;L^2(\mathbb R^3))$ ensures the energy balance law.
From the pressure equation $-\Delta\Pi=\text{div}\text{div}(u\otimes u)$, we have
\[
 \|\Pi\|_{L^2(0,T;L^2(\mathbb R^3))}
 \le C\|u\|_{L^4(0,T;L^4(\mathbb R^3))}^{\,2}.
\]
Hence, Kukavica's result extends the classical  energy class due to Lions.
Inspired by recent work on higher integrability under supercritical
assumptions~\cite{[BW],[Barker],[BY24],[WW]}, Wang, Yang
and Ye~\cite{[WYY]} derived energy equality criteria for suitable weak
solutions of the Navier--Stokes equations involving the pressure
% SOURCE 002.pdf（首行承接 001 最后一句）
at a first potential blow-up time.
 It should be pointed out that the mentioned above lines $2/p+2/q=1$, $1/p+3/q=1$,   $1/p+ 3/q=2$ and   $1/p+ 6/(5q)=1$
also appear in the study of the regularity of weak
solutions (see the following table).
\begin{center}
\small
\setlength{\tabcolsep}{4pt}
\renewcommand{\arraystretch}{1.45}
\begin{tabular}{|c|c|c|c|c|}
\hline
 Quantity & \(u\) & \(\nabla u\) & \(\Pi\) & \(\nabla\Pi\) \\
\hline
 Critial lines & \begin{tabular}{@{}c@{}}
     \rule{0pt}{4.1ex}\(\dfrac{1}{p}+\dfrac{1}{q}=\dfrac12\)\\[10pt]
     \(\dfrac{1}{p}+\dfrac{3}{q}=1\)\rule[-2.3ex]{0pt}{0pt}
   \end{tabular}
 & \begin{tabular}{@{}c@{}}
     \rule{0pt}{4.1ex}\(\dfrac{1}{p}+\dfrac{6}{5q}=1\)\\[10pt]
     \(\dfrac{1}{p}+\dfrac{3}{q}=2\)\rule[-2.3ex]{0pt}{0pt}
   \end{tabular}
 & \begin{tabular}{@{}c@{}}
     \rule{0pt}{4.1ex}\(\dfrac{1}{p}+\dfrac{1}{q}=1\)\\[10pt]
     \(\dfrac{1}{p}+\dfrac{3}{q}=2\)\rule[-2.3ex]{0pt}{0pt}
   \end{tabular}
 & \begin{tabular}{@{}c@{}}
     \rule{0pt}{4.1ex}\(\dfrac{2}{p}+\dfrac{3}{q}=\dfrac72\)\\[10pt]
     \(\dfrac{1}{p}+\dfrac{3}{q}=3\)\rule[-2.3ex]{0pt}{0pt}
   \end{tabular} \\
\hline
 \begin{tabular}{@{}l@{}}Borderline of\\
   \(u\in L^{\infty}L^{2^{+}}\)\end{tabular}
 & \begin{tabular}{@{}l@{}}Gustafson--\\Kang--Tsai~\cite{[GKT]}\end{tabular}
 & Wang--Wei--Ye~\cite{[WWY]}
 & \begin{tabular}{@{}l@{}}\rule{0pt}{2.8ex}Barker--Wang~\cite{[BW]}\\
     Wang--Yang--Ye~\cite{[WYY]}\\
     Wang--Wei--Ye~\cite{[WWY]}\rule[-1.0ex]{0pt}{0pt}\end{tabular}
 & Wang--Wei--Ye~\cite{[WWY]} \\
\hline
 Energy identity
 & \begin{tabular}{@{}l@{}}\rule{0pt}{2.8ex}Lions~\cite{[Lions]}\\
     Shinbrot~\cite{[Shinbrot]}\\
     Taniuchi~\cite{[Taniuchi]}\\
     Beir\~ao da Veiga--\\Yang~\cite{[BY]}\rule[-1.0ex]{0pt}{0pt}\end{tabular}
 & \begin{tabular}{@{}l@{}}Berselli--Chiodaroli~\cite{[BC]}\\[3pt]
     Beir\~ao da Veiga\\
     --Yang~\cite{[BY2]}\\[3pt]Zhang~\cite{[Zhang]}\end{tabular}
 & \begin{tabular}{@{}l@{}}\(p=q=2\) due to\\Kukavica~\cite{[Kukavica]}\end{tabular}
 & \rule[0.5ex]{2.7em}{0.4pt} \\
\hline
\end{tabular}
\end{center}

This inspires us to ask whether the condition
\[
 \Pi\in L^p(0,T;L^q(\mathbb R^3))\quad\text{with}\quad
 \frac{1}{p}+\frac{1}{q}=1
 \quad\text{or}\quad
 \frac{1}{p}+\frac{3}{q}=2 ,
\]
or the condition
\[
 \nabla\Pi\in L^p(0,T;L^q(\mathbb R^3))\quad\text{with}\quad
 \frac{1}{p}+\frac{3}{q}=3
 \quad\text{or}\quad
 \frac{2}{p}+\frac{3}{q}=\frac72
\]
ensures energy conservation for weak solutions of the Navier--Stokes
equations. The objective of this paper is to consider this issue. We now formulate our result as follow. 
 \begin{theorem}\label{the1.1}
 Let the pair $(u,\Pi)$ be a  Leray-Hopf weak solution to the Navier-Stokes equations on $ \mathbb{R}^3\times (0,T)$ in the sense of definition \ref{defi}.
Then for any $t\in [0,T]$, the energy equality of weak solutions
\be\label{EI}
\|u(t)\|_{L^2(\mathbb{R}^{3})}^{2}+2 \int_{0}^{t}\|\nabla u\|_{L^{2}(\mathbb{R}^{3})}^{2}ds= \|u_0\|_{L^{2}(\mathbb{R}^{3})}^{2}
\ee
is valid if one of the following  conditions is satisfied,
\begin{enumerate}[(1)]
	\item $\Pi\in L^p(0,T;L^q(\mathbb{R}^{3})),  1/p+1/q=1,  2\le q\le\infty;$ \label{EIL002} \label{EIL001}
	\item $\Pi\in L^p(0,T;L^q(\mathbb{R}^{3})),  1/p+3/q= 2, 3/2\le q<2;$
	\item $\nabla\Pi\in L^p(0,T;L^q(\mathbb{R}^{3})),  1/p+3/q= 3,  1\le q\le6/5;$ \label{EIL003}
	\item $	\nabla\Pi\in L^p(0,T;L^q(\mathbb{R}^{3})),  2/p+3/q= 7/2,  6/5\le q\le2.$ \label{EIL004}
\end{enumerate}
 \end{theorem}
Theorem \ref{the1.1} is a generalization of Kukavica's result \cite{[Kukavica]}. It is an
improvement of classical Shinbrot's energy conservation criteria in~\cite{[Shinbrot]} and the corresponding
results in~\cite{[BY],[Taniuchi],[Shinbrot]}. For energy conservation criteria based on the velocity and the gradient
of the velocity, the key point is to derive an evolution equation of the  energy density $\f12| {u}^{\varepsilon}|^{2}$ via Reynolds stress tensor $( {u} \otimes  {u})^{\varepsilon}- {u}^{\varepsilon}\otimes {u}^{\varepsilon}$ due to   the convection term, that is,
\be
\f12\f{d}{dt}\int| {u}^{\varepsilon}|^{2}dx-\int|\nabla{u}^{\varepsilon}|^{2}dx= \int\text{div}[( {u} \otimes  {u})^{\varepsilon}- {u}^{\varepsilon}\otimes {u}^{\varepsilon}]\cdot udx.
\ee
After a time integration, it is enough to prove that the right-hand side converges to zero under the additional condition of the velocity or its gradient (see, e.g.,  \cite{[BY2],[BC],[Galdi],
[BCS],[CL],[Shvydkoy],[Zhang]} and   references therein). Indeed, this also applied to the energy conservation of the Euler equations( see~\cite{[CCFS],[CET],[Eyink]}).
  Since the pressure is missed in this deduction, it seems that
 this argument    breaks down for the derivation of Theorem ~\ref{the1.1}. To circumvent this difficulty, we invoke
the recently renormalization technique for energy conservation
of weak solutions introduced by Demmel and
Wiedemann in \cite{[DW]}, where they demonstrated energy rigidity for the
two-dimensional anisotropic Navier--Stokes equations. Precisely, Demmel and Wiedemann
studied the energy identity of the horizontal component equation of the anisotropic Navier--Stokes equations and proved that
\[
 \begin{aligned}
 &\int_{\mathbb R^2}\beta(u_1(t))\,dx
 +\int_s^t\!\int_{\mathbb R^2}
       \beta''(u_1)(\partial_{x_1}u_1)^2\,dx\,d\tau\\
 &\qquad=\int_{\mathbb R^2}\beta(u_1(s))\,dx
 +\int_s^t\!\int_{\mathbb R^2}
       \Pi\,\beta''(u_1)\partial_{x_1}u_1\,dx\,d\tau .
 \end{aligned}
\]
We notice that this method helps us to capture the role of the pressure in the energy conservation of weak solutions in the Navier-Stokes equations.
Indeed, for the pressure
term, we conclude by  $\beta''(u_i) \neq\beta''(u_j)$ for $i\ne j$ that
\[
 \sum_{i=1}^3\int_s^t\int_{\mathbb R^3}(\partial_i\Pi)\beta'(u_i)\,dxd\tau
 =-\sum_{i=1}^3\int_s^t\int_{\mathbb R^3}
       \Pi\,\beta''(u_i)\,\partial_i u_i\,dxd\tau\neq0.
\]
 For the   convection term of every velocity component
equation, we have
$$
 \int_s^t\int_{\mathbb R^3}(u\cdot\nabla u_i)\beta'(u_i)\,dxd\tau
 =\int_s^t\int_{\mathbb R^3}u\cdot\nabla\beta(u_i)\,dxd\tau=0,$$
which is derived  from $\nabla\cdot u=0$,  boundedness of $\beta'$,
  $u\in L^\infty(0,T;L^2(\mathbb R^3))$ and
$\nabla u\in L^2(0,T;L^2(\mathbb R^3))$.
The critical  point has changed from proving that $u\cdot \nabla u\cdot u$  belongs to $  L^1(0,T;L^1(\mathbb R^3))$ to showing that $u\cdot \nabla \Pi \in L^1(0,T;L^1(\mathbb R^3))$. It is worth pointing out that
the   renormalized concept was initialed in the study of the transport scaler  
equation by DiPerna  and  Lions in \cite{[DL]}(see also \cite{[Lions1]}). Hence, it is natural to consider  the   component equation of the  Navier--Stokes equations in the deduction of Theorem \ref{the1.1}.
Ignoring the pressure, the component equation  is  more like a 
transport 
equation.
 In addition, almost all previous studies involving the pressure in the Navier-Stokes equations
 require the strong $(p, p)$ type inequality of Riesz operator (see \cite{[BW],[WWY],[Barker],[BG],[Galdi],[Zhou1],[Zhou3]}). Here
 we would like to apply the weak $(1,1)$ type inequality of Riesz operator to get the first result in this theorem.
It should be pointed out that Demmel and
Wiedemann's  renormalized technique   is very useful in the study of weak solutions of the viscous fluid (see \cite{[WWYm],[WWYc],[Wu]}).

 \section{ Preliminaries}\label{sec2}

\setcounter{section}{2}\setcounter{equation}{0}
 First, we introduce some notations used in this paper.
 For $p\in [1,\,\infty]$, the notation $L^{p}(0,\,T;X)$ stands for the set of measurable functions on the interval $(0,\,T)$ with values in $X$ and $\|f(\cdot,t)\|_{X}$ belonging to $L^{p}(0,\,T)$.
   We shall denote by $\langle f,\,g\rangle$ the $L^{2}$ inner product of $f$ and $g$.
 The classical Sobolev norm $\|\cdot\|_{H^{s}}$  is defined as   $\|f\|^{2} _{{H}^{s}}= \int_{\mathbb{R}^{3}} (1+|\xi|)^{2s}|\hat{f}(\xi)|^{2}d\xi$, $s\in \mathbb{R}$.
  We denote by  $ \dot{H}^{s}$ homogenous Sobolev spaces with the norm $\|f\|^{2} _{\dot{H}^{s}}= \int_{\mathbb{R}^{3}} |\xi|^{2s}|\hat{f}(\xi)|^{2}d\xi$. Throughout this paper, we will use the summation convention on repeated indices. $C$ will denote positive absolute constants which may be different from line to line unless otherwise stated in this paper.

  For the convenience  of reader, we present the definitions of the Leray-Hopf weak solutions   to the incompressible  Navier-Stokes
equations.
\begin{definition}\label{defi}[Leray-Hopf \cite{[Hopf],[Leray1]}]
Let $u_0\in L^2(\mathbb{R}^3)$ be a divergence--free vector field.
Then there exists a weak solution $(u,\,\Pi)$ to Navier-Stokes equations \eqref{NS} such that
\begin{enumerate}[$( i )$]
 \item $u\in L^{\infty}(0,T;L^{2}(\mathbb{R}^3))\cap L^{2}(0,T;W^{1,2}(\mathbb{R}^3)).$
\item $(u,~\Pi)$~solves the equations $\eqref{NS}_1$ in the sense of distributions, namely
\[
\int_{0}^{T}\int_{\mathbb{R}^{3}} u(t) \phi_{t}(t) +  \nabla u(t)\cdot
\nabla\phi(t)
+  (u(t)\otimes u(t))\cdot\nabla\phi(t)dx \,dt =\int_{\mathbb{R}^{3}} u(0) \phi(0)dx\]
 for all $\phi \in
C_{0}^{\infty}(\mathbb{R}^3\times [0,\,T))$ with $\Div\, \phi=0. $
\item $u$ satisfies the energy inequality for $0\leq t<T,$
\begin{equation}\label{e:leray1}
\ba
 \frac{1}{2}\int_{\mathbb{R}^3} |u (x,t)|^2 dx+ \int_0^t \int_{\mathbb{R}^3}
|\nabla u(x,\tau)|^2 dx d\tau
\leq \frac{1}{2}\int_{\mathbb{R}^3} |u_{0}(x)|^2 dx.
\ea
\end{equation}
 \end{enumerate}
\end{definition}

Next, we present some basic facts on Lorentz spaces.
For $p,q\in[1,\infty]$, we define
$$
\|f\|_{L^{p,q}(\Omega)}=\left\{\ba
&\B(p\int_{0}^{\infty}\alpha^{q}|\{x\in \Omega:|f(x)|>\alpha\}|^{\f{q}{p}}\f{d\alpha}{\alpha}\B)^{\f{1}{q}} , ~~~q<\infty; \\
 &\sup_{\alpha>0}\alpha|\{x\in \Omega:|f(x)|>\alpha\}|^{\f{1}{p}} ,~~~q=\infty.
\ea\right.
$$	

We list the properties of Lorentz spaces  as follows.
\begin{itemize}
\item Interpolation characteristic of Lorentz spaces \cite{[BL]}:
\be\label{Interpolation characteristic}
(L^{p_{0},q_{0}}(\mathbb{R}^{n}),L^{p_{1},q_{1}}(\mathbb{R}^{n}))_{\theta,q}=L^{p,q}(\mathbb{R}^{n})
~~~~\text{with}~~~ \f{1}{p}=\f{1-\theta}{p_{0}}+\f{\theta}{p_{1}},~0<\theta<1.\ee

\item
Weak (1,1) type  inequality of Riesz transform   \cite{[Duoandikoetxea]}:
\be\|R_{j}f\|_{L^{1,\infty}(\mathbb{R}^{n})}\leq C\| f\|_{L^{1}(\mathbb{R}^{n})}.\label{brl}\ee

\end{itemize}

\section{Energy conservation for the incompressible Navier-Stokes equations}  \label{sec3}
\setcounter{section}{3}\setcounter{equation}{0}
The proof of Theorem \ref{the1.1} proceeds in two steps. In the spirit of Demmel and Wiedemann's work \cite{[DW]}, we first use the
renormalized formulation to show that energy conservation holds under either
a joint condition on the velocity $u$ and the pressure gradient $\nabla\Pi$
or a condition on the pressure alone. An interpolation argument then yields
the pressure criterion stated in this theorem.
	\begin{prop}\label{pro1}
	Let $u$ be a weak solution to \eqref{NS}.   For each $i=1,2,3$, and each $\beta\in C^2(\R)$ with $\beta(0)=\beta'(0)=0$ and $\beta',\beta''$ bounded, the component $u_i$ is a renormalized solution.
	Moreover, if either
	\begin{equation}\label{square}
		\Pi\in L^2(0,T;L^2(\mathbb{R}^{3})),
	\end{equation}
	or, for conjugate pairs $(p, p')$ and $(q, q')$ in $[1,\infty]$,
	\begin{equation}\label{dual}
		\nabla\Pi\in L^p(0,T;L^q(\mathbb{R}^{3})),\qquad u\in L^{p'}(0,T;L^{q'}(\mathbb{R}^{3})),
	\end{equation}
	then the following energy identity holds  for every $0\le s<t\le T$,
	\begin{equation}\label{balance}
		\frac12\norm{u(t)}_{L^2(\mathbb{R}^{3})}^2+\int_s^t\norm{\nabla u(\tau)}_{L^2(\mathbb{R}^{3})}^2 d\tau
		=\frac12\norm{u(s)}_{L^2(\mathbb{R}^{3})}^2 .
	\end{equation}
\end{prop}

\begin{proof}
	\underline{Step 1: Renormaliztion}
	
Let  $\eta_\varepsilon$ be a smooth, nonnegative, compactly supported spatial mollofier of unit mass. Write $f^\varepsilon=\eta_\varepsilon*f$ and fix a component $i$. Mollifying the $i$th component of the momentum equation in space gives
\be\label{3.2}\ba
\partial_\tau u_i^\varepsilon
+(u\cdot\nabla u_i)^\varepsilon
+(\partial_i\Pi)^\varepsilon-\Delta u_i^\varepsilon=0.
\ea\ee
For each fixed $\varepsilon$, we claim that the mollified velocity component  $u_i^\varepsilon$ is absolutely continuous in time. Since
$u\in L^\infty(0,T;L^2(\mathbb{R}^3))\cap L^2(0,T;\dot W^{1,2}(\mathbb{R}^3))$,
Young's convolution inequality and H\"older's inequality give
\begin{align*}
	\|(u\cdot\nabla u_i)^\varepsilon\|_{L^2(0,T;L^2(\mathbb{R}^{3}))}
	&\le \|\eta_\varepsilon\|_{L^2 (\mathbb R^3)}
	\|u\cdot\nabla u_i\|_{L^2(0,T;L^1(\mathbb{R}^{3}))}\\
	&\le \|\eta_\varepsilon\|_{L^2 (\mathbb R^3)}
	\|u\|_{  L^\infty(0,T;L^2(\mathbb{R}^{3}))}
	\|\nabla u_i\|_{L^2(0,T;L^2(\mathbb{R}^{3}))},\\
	\|\Delta u_i^\varepsilon\|_{L^2(0,T;L^2(\mathbb{R}^{3}))}
	&\le \|\nabla\eta_\varepsilon\|_{L^1 (\mathbb R^3)}
	\|\nabla u_i\|_{L^2(0,T;L^2(\mathbb{R}^{3}))}.
\end{align*}
Under the pressure assumption   $\Pi\in L_t^2L^2_x(\mathbb{R}^3)$, we have
\[
\|(\partial_i\Pi)^\varepsilon\|_{L^2(0,T;L^2(\mathbb{R}^{3}))}
\le \|\partial_i\eta_\varepsilon\|_{L^1 (\mathbb R^3)}
\|\Pi\|_{L^2(0,T;L^2(\mathbb{R}^{3}))}.
\]
while under the pressure-gradient hypothesis,  taking the divergence of the momentum equation and using the divergence-free condition, we obtain $$-\Delta\Pi=\sum_j^3\partial_j(u\cdot\nabla u_j).$$
By virtue of the boundedness of the Riesz transforms, it yields
\begin{equation*}\ba
\|\nabla\Pi\|_{L^1(0,T;L^{3/2}(\mathbb{R}^{3}))}
&\le C\|(u\cdot\nabla)u\|_{ L^1(0,T;L^{3/2}(\mathbb{R}^{3}))}\le C\|u\|_{L^2(0,T;L^6(\mathbb{R}^{3}))}\|\nabla u\|_{L^2(0,T;L^2(\mathbb{R}^{3}))},
\ea\end{equation*}
which together with  Young's convolution  inequality implies
\begin{align*}
\|(\partial_i \Pi )^\varepsilon \|_{L^1(0,T;L^{ 2}(\mathbb{R}^{3}))} \lesssim \| \eta_\varepsilon\|_{L^{\f{6}{5}}(\mathbb{R}^{3}))}\|\partial_i\Pi\|_{L^1(0,T;L^{3/2}(\mathbb{R}^{3}))}.
\end{align*}
In either case,  the mollified equation  \eqref{3.2} and the preceding bounds yield  $ u^\varepsilon_i\in W^{1,1}(0,T;L^2(\mathbb{R}^3))$. Its absolutely continuous representative coincides at every time with $\eta_\varepsilon*u_i(t)$ by weak continuity,  which  guarantees the chain rule for Sobolev functions.

Let $\beta \in C^2(\mathbb{R})$ satisfy $\beta(0)=\beta^{\prime}(0)=0, \beta^{\prime}, \beta^{\prime\prime}\in L^\infty(\mathbb{R})$. Multiplying \eqref{3.2} by $\beta^{\prime}(u^\varepsilon_i)$ integrating by parts over $(s,t)\times \mathbb{R}^3$ gives
\be\label{3.3}\ba
\int_{\mathbb{R}^3}  \beta(u^\varepsilon_i(x,t)) dx &+\int_s^t\int_{\mathbb{R}^3} \beta^{\prime\prime}(u^\varepsilon_i) |\nabla u^\varepsilon_i|^2 dxd\tau=\int_{\mathbb{R}^3}  \beta(u^\varepsilon_i(x,s)) dx \\
&-\int_s^t\int_{\mathbb{R}^3} (u\cdot \nabla u_i)^\varepsilon \beta^{\prime}(u^\varepsilon_i) dxd\tau -\int_s^t\int_{\mathbb{R}^3} \partial_i \Pi^\varepsilon \beta^{\prime}(u^\varepsilon_i) dxd\tau.
\ea\ee
For endpoint integrals in  \eqref{3.3},
Since  weak solutions satisfy $u\in C([0,T];L^{2}(\mathbb{R}^{3}))$, $u_i^\varepsilon(t)\to u_i(t)$ strongly in $L^2(\mathbb{R}^{3})$ for each $t\in[0,T]$. As a result, we get, for $\tau\in \{s,t\}$, 
\be\label{3.3-0}\ba
&\left|\int_{\mathbb{R}^3}  \beta(u^\varepsilon_i(x,\tau)) dx-\int_{\mathbb{R}^3}  \beta(u_i(x,\tau)) dx\right|\\
\leq &\left\|(u^\varepsilon_i(x,\tau)-u_i(x,\tau))\int_0^1\beta^{'}((1-\theta)u_i(x,t)+\theta u_i^\varepsilon(x,\tau))d\theta \right\|_{L^1(\mathbb{R}^{3})}\\
\leq & C\|\beta^{''}\|_{L^\infty(\mathbb{R}^{3})}\left((\|u_i^\varepsilon (x,\tau)\|_{L^2(\mathbb{R}^{3})}+\|u_i(x,\tau)\|_{L^2(\mathbb{R}^{3})}\right)\|u_i^\varepsilon (x,\tau)-u_i(x,\tau)\|_{L^2(\mathbb{R}^{3})}\to 0,
\ea\ee
where $\varepsilon\to  0.$\\
For the dissipation term, by the dominated convergence theorem, together with the almost-everywhere convergence $u_i^\varepsilon\to u_i$, the continuity of $\beta^{''}$, and $\nabla u\in L^2_tL^2(\mathbb{R}^{3})$, we conclude that 
\be\label{3.3_1}\ba
&\left|\int_s^t\int_{\mathbb{R}^3}\beta^{''}(u_i^\varepsilon)|\nabla u_i^\varepsilon|^2 -\beta^{''}(u_i) |\nabla u_i|^2 dxd\tau \right|\\
\leq &\left|\int_s^t\int_{\mathbb{R}^3}\beta^{''}(u_i^\varepsilon)(|\nabla u_i^\varepsilon|^2 -|\nabla u_i|^2)+(\beta^{''}(u_i^\varepsilon)-\beta^{''}(u_i)) |\nabla u_i|^2 dxd\tau \right|\\
\leq &C\left(\|\beta^{''}\|_{L^\infty(0,T;L^\infty(\mathbb{R}^{3}))}\||\nabla u^\varepsilon_i|^2 -|\nabla u_i|^2\|_{L^1(0,T;L^1(\mathbb{R}^{3}))}+\int_s^t\int_{\mathbb{R}^3} |\beta^{''}(u_i^\varepsilon)-\beta^{''}(u_i)| |\nabla u_i|^2 dxd\tau\right)\\
 \to& 0, ~\text{as} ~ \varepsilon \to 0. 
\ea\ee

To handle the transport term on the right-hand side of \eqref{3.3}, by virtue of the divergence-free condition, we have
$$\int_s^t\int_{\mathbb{R}^3} (u\cdot \nabla u_i^\varepsilon) \beta^{\prime}(u^\varepsilon_i) dxd\tau=\int_s^t\int_{\mathbb{R}^3} u\cdot \nabla  \beta (u^\varepsilon_i) dxd\tau=0,
$$
which together with the H\"older inequality yields
\be\label{3.4}\ba
&\int_s^t\int_{\mathbb{R}^3} (u\cdot \nabla u_i)^\varepsilon \beta^{\prime}(u^\varepsilon_i) dxd\tau\\=&\int_s^t\int_{\mathbb{R}^3}\left[ (u\cdot\nabla u_i)^\varepsilon -u\cdot\nabla u_i^\varepsilon\right] \beta^{\prime}(u^\varepsilon_i) dxd\tau\\
=& \int_s^t\int_{\mathbb{R}^3} \left[ (u\cdot\nabla u_i)^\varepsilon- (u\cdot\nabla u_i)\right] \beta^{\prime}(u^\varepsilon_i) dxd\tau +\int_s^t\int_{\mathbb{R}^3} u\cdot\left[\nabla u_i -\nabla u_i^\varepsilon\right] \beta^{\prime}(u^\varepsilon_i) dxd\tau\\
\lesssim &\| (u\cdot\nabla u_i)^\varepsilon- (u\cdot\nabla u_i)\|_{L^1(0,T;L^1(\mathbb{R}^{3}))}+ \|u\|_{L^\infty_tL^2(\mathbb{R}^{3})}\|\nabla u_i -\nabla u_i^\varepsilon\|_{L^2(0,T;L^2(\mathbb{R}^{3}))}\to 0,~\text{as}~\varepsilon \to0.
\ea\ee
We now pass to the limit in the pressure term in \eqref{3.3} under eacy hypothesis.

{\bf Case 1:} $\Pi \in L^2(0,T;L^2(\mathbb{R}^3)).$

Using the integration by parts, we arrive at
\be\label{3.5}
\int_s^t\int_{\mathbb{R}^3} \partial_i \Pi^\varepsilon \beta^{\prime}(u_i^\varepsilon) dxd\tau =- \int_s^t\int_{\mathbb{R}^3}  \Pi^\varepsilon \beta^{\prime\prime}(u_i^\varepsilon) \partial_i u_i^\varepsilon  dxd\tau.
\ee
To pass to the limit on the right-hand side,  we use the H\"older inequality to  obtain
\be\label{3.6}\ba
&| \int_s^t\int_{\mathbb{R}^3}  \Pi^\varepsilon \beta^{\prime\prime}(u_i^\varepsilon) \partial_i u_i^\varepsilon  dxd\tau- \int_s^t\int_{\mathbb{R}^3}  \Pi \beta^{\prime\prime}(u_i) \partial_i u_i  dxd\tau|\\
\leq &\|\Pi^\varepsilon \partial_i u^\varepsilon _i -\Pi \partial_i u_i \|_{L^1(0,T;L^1(\mathbb{R}^{3}))}\|\beta^{\prime\prime} (u^\varepsilon_i) \|_{L^\infty(0,T;L^\infty(\mathbb{R}^{3}))}\\&+\|\Pi \partial_i u_i\|_{L^1(0,T;L^1(\mathbb{R}^{3}))}\|\beta^{\prime\prime} (u^\varepsilon_i)-\beta^{\prime\prime} (u_i)\|_{L^\infty_tL^\infty(\mathbb{R}^{3})}\\
\lesssim & \|\Pi \|_{L^2(0,T;L^2(\mathbb{R}^{3}))}\|\nabla u\|_{L^2(0,T;L^2(\mathbb{R}^{3}))} \|\beta^{\prime\prime}\|_{L^\infty(0,T;L^\infty(\mathbb{R}^{3}))}.
\ea\ee
Since  $\Pi \in L^2(0,T;L^2(\mathbb{R}^3))$ and  $\nabla u\in L^2(0,T;L^2(\mathbb{R}^3))$, the assumptions of $\beta$ yield
\be\label{3.7}
\|\Pi^\varepsilon \partial_i u^\varepsilon _i -\Pi \partial_i u_i \|_{L^1_tL^1(\mathbb{R}^{3})}\to 0, ~\text{and}~ \beta^{\prime\prime} (u^\varepsilon_i)\to \beta^{\prime\prime} (u_i)~a.e. ~\text{as}~ \varepsilon \to 0.
\ee
Using  \eqref{3.6} and \eqref{3.7}, and applying the dominated convergence theorem, we obtain
\be\label{3.8}
\B| \int_s^t\int_{\mathbb{R}^3}  \Pi^\varepsilon \beta^{\prime\prime}(u_i^\varepsilon) \partial_i u_i^\varepsilon  dxd\tau- \int_s^t\int_{\mathbb{R}^3}  \Pi \beta^{\prime\prime}(u_i) \partial_i u_i  dxd\tau\B|\to 0,~\text{as} ~\varepsilon \to 0.
\ee
Hence, taking the limits on both sides of \eqref{3.3}, combining \eqref{3.3-0} and \eqref{3.8}, we obtain
	\be\label{3.0}
\ba
\int_{\mathbb{R}^3}\beta(u_i(t))dx &+\int_s^t\int_{\mathbb{R}^3} \beta^{\prime\prime}(u_i)|\nabla u_i|^2 dxd\tau \\
&=\int_{\mathbb{R}^3}\beta(u_i(s)) dx +\int_s^t\int_{\mathbb{R}^3} \Pi \beta^{\prime\prime}(u_i) \partial_i u_i dxd\tau.
\ea\ee

{\bf Case 2:} $\nabla \Pi \in L^p(0,T;L^q(\mathbb{R}^3)), u\in  L^{p^{\prime}}(0,T;L^{q^{\prime}}(\mathbb{R}^3)),  ~\text{with}~ \frac{1}{p}+\frac{1}{p^{\prime}}=1 ~\text{and}~ \frac{1}{q}+\frac{1}{q^{\prime}}=1$.

In light of the mean value theorem, we deduce that
\be\label{3.9}\ba
\|\beta^{\prime}(u^\varepsilon_i) -\beta^{\prime}(u_i)\|_{L^{p^\prime}(0,T;L^{q^\prime}(\mathbb{R}^{3}))}\lesssim \|\beta^{\prime\prime}\|_{L^\infty(0,T;L^\infty(\mathbb{R}^{3}))}\|u^\varepsilon_i -u_i\|_{ L^{p^\prime}(0,T;L^{q^\prime}(\mathbb{R}^{3}) )},~\text{as}~\varepsilon\to0,
\ea\ee
where $1\leq p^\prime, q^\prime <\infty$.
For the term invovling the pressure gradient, H\"older's inequality gives
\be\label{3.10}\ba
&\|\partial_i \Pi^\varepsilon \beta^{\prime}(u^\varepsilon_i) -\partial_i \Pi \beta^{\prime}(u_i)\|\\
\lesssim& \|\partial_i \Pi^\varepsilon -\partial_i \Pi\|_{L^{p}_tL^{q}(\mathbb{R}^{3})}\|\beta^{\prime }(u_i^\varepsilon)\|_{L^{p^\prime}(0,T;L^{q^\prime}(\mathbb{R}^{3}) )}\\&+\|\partial_i \Pi\|_{L^{p}(0,T;L^{q}(\mathbb{R}^{3}))}
\|\beta^\prime(u^\varepsilon_i)-\beta^\prime(u_i)\|_{L^{p^\prime}(0,T;L^{q^\prime}(\mathbb{R}^{3}))}\\
\lesssim& \|\partial_i \Pi\|_{L^{p}(0,T;L^{q}(\mathbb{R}^{3}))}\|\beta^{\prime\prime}
\|_{L^\infty(0,T;L^\infty(\mathbb{R}^{3})}\|u_i\|_{L^{p^\prime}(0,T;L^{q^\prime}(\mathbb{R}^{3}))},
\ea\ee
which together with the dominated convergence theorem yields
\be\label{3.12}
\ba
|\int_s^t\int_{\mathbb{R}^3} \partial_i \Pi^\varepsilon \beta^{\prime}(u^\varepsilon_i) dxd\tau- \int_s^t\int_{\mathbb{R}^3} \partial_i \Pi \beta^{\prime}(u_i) dxd\tau| \to 0, ~\text{as}~\varepsilon \to0.
\ea\ee
Hence, passing to the limit in the mollified identity gives	\be\label{3.1}
\ba
\int_{\mathbb{R}^3}\beta(u_i(t))dx &+\int_s^t\int_{\mathbb{R}^3} \beta^{\prime\prime}(u_i)|\nabla u_i|^2 dxd\tau \\
&=\int_{\mathbb{R}^3}\beta(u_i(s)) dx +\int_s^t\int_{\mathbb{R}^3} \partial_i\Pi \beta^{\prime}(u_i)   dxd\tau.
\ea\ee

\underline{Step 2: Recovering the energy identity. }

Choose an even cutoff function $\chi\in C_c^\infty((-2,2))$ with $0\le\chi\le1$ and $\chi=1$ on $[-1,1]$. Define the truncation by
\begin{equation}\label{3.13}
	\beta_R''(z)=\chi(z/R),\qquad
	\beta_R'(z)=\int_0^z\chi(y/R)\,\mathrm{d}y,\qquad
	\beta_R(z)=\int_0^z\beta_R'(y)\,\mathrm{d}y .
\end{equation}
The definition gives  $\|\beta_R'\|_\infty\le2R$ and $\|\beta_R''\|_\infty\le1$.  Moreover, for  $|z|\le R$, direct integration gives $\beta_R'(z)=z$ and $\beta_R(z)=z^2/2$. Moreover,  on the whole real line, we infer that
\be\label{3.14}\ba
&	0\le\beta_R(z)\le |z|^2/2,\qquad |\beta_R'(z)|\le |z|,\qquad 0\le\beta_R''(z)\le1,\nonumber\\
&	|\beta_R'(z)-z|\le |z|\,\mathrm{1}_{\{|z|>R\}},\qquad
	|\beta_R''(z)-1|\le\mathrm{1}_{\{|z|>R\}} .
\ea\ee
{\bf The pressure hypothesis: $\Pi\in L^2(0,T;L^2(\mathbb{R}^3))$.}

Taking $\beta = \beta_R$ in \eqref{3.0} and summing over $i=1,2,3$ gives
\be\label{3.15}
\ba
\sum_{i=1}^{3}\int_{\mathbb{R}^3}\beta_R(u_i(t))dx &+\sum_{i=1}^{3}\int_s^t\int_{\mathbb{R}^3} \beta_R^{\prime\prime}(u_i)|\nabla u_i|^2 dxd\tau \\
&=\sum_{i=1}^{3}\int_{\mathbb{R}^3}\beta_R(u_i(s)) dx +\sum_{i=1}^{3}\int_s^t\int_{\mathbb{R}^3} \Pi \beta_R^{\prime\prime}(u_i) \partial_i u_i dxd\tau.
\ea\ee
Since the divergence-free condition implies the cancellation
\be\label{3.16}\sum_{i=1}^{3}\int_s^t\int_{\mathbb{R}^3} \Pi \partial_i u_i dxd\tau=0,\ee
then combining \eqref{3.17}  and  \eqref{3.19} with the dominated convergence theorem allow us to obtain
\be\label{3.17}\ba
&|\sum_{i=1}^{3}\int_s^t\int_{\mathbb{R}^3} \Pi \beta_R^{\prime\prime}(u_i) \partial_i u_i dxd\tau|\\=&|\sum_{i=1}^{3}\int_s^t\int_{\mathbb{R}^3} \Pi \left(\beta_R^{\prime\prime}(u_i) -1\right)\partial_i u_i dxd\tau|\\
\lesssim& \int_s^t\int_{\mathbb{R}^3} \Pi  |\nabla u|  \mathrm{1}_{\{|u|>R\}} dxd\tau \to 0,~\text{as}~R\to \infty.
\ea\ee
For the energy and dissipation terms, the bounds in \eqref{3.14} and dominated convergence theorem  give
\be\label{3.18}\ba
&\sum_{i=1}^{3}\int_{\mathbb{R}^3}\beta_R(u_i(t))dx \to \int_{\mathbb{R}^3} \f{|u|^2}{2} dx,\\ &\sum_{i=1}^{3}\int_s^t\int_{\mathbb{R}^3} \beta_R^{\prime\prime}(u_i)|\nabla u_i|^2 dxd\tau \to \int_s^t\int_{\mathbb{R}^3} |\nabla u|^2 dxd\tau, ~\text{as}~ R\to \infty.
\ea\ee
Then passing to the limits in \eqref{3.15} as  $R\to\infty$ and using  \eqref{3.16} and \eqref{3.17}, we obtain the energy identity
\be\label{3.19}\ba
\int_{\mathbb{R}^3} \f{|u(x,t)|^2}{2} dx+\int_s^t\int_{\mathbb{R}^3} |\nabla u|^2 dxd\tau=\int_{\mathbb{R}^3} \f{|u(x,s)|^2}{2} dx.
\ea\ee
{\bf The pressure-gradient hypothesis: $\nabla \Pi \in L^p(0,T;L^q(\mathbb{R}^3)),~\text{and}~ u\in  L^{p^{\prime}}(0,T;L^{q^{\prime}}(\mathbb{R}^3)),  ~\text{with}~ \frac{1}{p}+\frac{1}{p^{\prime}}=1, \frac{1}{q}+\frac{1}{q^{\prime}}=1$.}

As in the derivation of \eqref{3.15}, we set $\beta = \beta_R$ in \eqref{3.0} and sum over $i=1,2,3$ to obtain
\be\label{3.20}
\ba
\sum_{i=1}^{3}\int_{\mathbb{R}^3}\beta_R(u_i(t))dx &+\sum_{i=1}^{3}\int_s^t\int_{\mathbb{R}^3} \beta_R^{\prime\prime}(u_i)|\nabla u_i|^2 dxd\tau \\
&=\sum_{i=1}^{3}\int_{\mathbb{R}^3}\beta_R(u_i(s)) dx +\sum_{i=1}^{3}\int_s^t\int_{\mathbb{R}^3} \partial_i \Pi \beta_R^{\prime}(u_i)  dxd\tau.
\ea\ee
To recover the energy identity, it remains to show that the pressure term vanishes as $R\to \infty$. For $p^\prime, q^\prime\in [1,\infty)$, the bounds in eqref{3.14} and the cancellation in  \eqref{3.16} yield
\be\label{3.21}\ba
&|\sum_{i=1}^{3}\int_s^t\int_{\mathbb{R}^3} \partial_i \Pi \beta_R^{\prime}(u_i)  dxd\tau|\\
\lesssim & |\int_s^t\int_{\mathbb{R}^3} \sum_{i=1}^{3}\partial_i \Pi \left(\beta_R^{\prime}(u_i)  -u_i\right)dxd\tau|\\
\lesssim &\|\nabla \Pi\|_{L^p_tL^q(\mathbb{R}^{3})} \|u\mathrm{1}_{\{|u|>R\}}\|_{L^{p^{\prime}}_tL^{q^{\prime}}(\mathbb{R}^{3})},~\text{as} ~R\to \infty.
\ea\ee
Combining \eqref{3.18}, \eqref{3.20}, and \eqref{3.21} gives the energy identity
\begin{equation*}
	\int_{\mathbb{R}^3} \f{|u(x,t)|^2}{2} dx+\int_s^t\int_{\mathbb{R}^3} |\nabla u|^2 dxd\tau=\int_{\mathbb{R}^3} \f{|u(x,s)|^2}{2} dx.
\end{equation*}
Then, we complete the proof of Proposition \ref{pro1}.
	\end{proof}
\begin{proof}[Proof of Theorem \ref{the1.1}]
To prove Theorem \ref{the1.1} by interpolation, we first express the pressure in terms of the velocity. Taking the divergence of the momentum equation and using the divergence-free condition, we obtain \be\label{pressureeq}
-\Delta\Pi=\text{div}\text{div}(u\otimes u),\ee
and hence
	\be\label{3.22}
\Pi=\sum_{i,j=1}^3 R_iR_j (u_i u_j).	
	\ee

{\bf Case 1:} Assume that  $\Pi\in L^p(0,T;L^q(\mathbb{R}^{3}))$ with $1/p+1/q=1,  2\le q\le\infty$.

From the interpolation inequality, we arrive at, for $q>2$,
% The manuscript has a square on the left of this pointwise inequality.
\[
  \|\Pi\|_{L^2(\mathbb{R}^3)}^2
  \le
  \|\Pi\|_{L^{1,\infty}(\mathbb{R}^3)}^{\frac{q-2}{2(q-1)}}
  \|\Pi\|_{L^q(\mathbb{R}^3)}^{\frac{q}{2q-2}} .
\]
Performing a time integration, we infer that
\[
  \begin{aligned}
  \int_0^T \|\Pi\|_{L^2(\mathbb{R}^3)}^2\,ds
  &\le \int_0^T
    \|\Pi\|_{L^{1,\infty}(\mathbb{R}^3)}^{\frac{q-2}{q-1}}
    \|\Pi\|_{L^q(\mathbb{R}^3)}^{\frac{q}{q-1}}\,ds \\
  &\le
    \|\Pi\|_{L^\infty(0,T;\,L^{1,\infty}(\mathbb{R}^3))}^{\frac{q-2}{q-1}}
    \int_0^T \|\Pi\|_{L^q(\mathbb{R}^3)}^{\frac{q}{q-1}}\,ds .
  \end{aligned}
\]
% The name after "Invoking the" was left blank in the manuscript.
Invoking the weak $(1,1)$ type inequality of Riesz operator, we conclude by \eqref{3.22}   that
\[
  \|\Pi\|_{L^\infty(0,T;\,L^{1,\infty}(\mathbb{R}^3))}
  \le C\,\||u|^2\|_{L^\infty(0,T;\,L^{1}(\mathbb{R}^3))}
  \le C\,\|u\|^2_{L^\infty(0,T;\,L^2(\mathbb{R}^3))},
\]
which means
\[
  \begin{aligned}
  \int_0^T \|\Pi\|_{L^2(\mathbb{R}^3)}^2\,ds
   \le
    C
    \int_0^T \|\Pi\|_{L^q(\mathbb{R}^3)}^{\frac{q}{q-1}}\,ds .
  \end{aligned}
\]
By Proposition \ref{pro1}, the assumption $\Pi\in L^p(0,T;L^q(\mathbb{R}^{3}))$ with $ \f{1}{p}+\f{1}{q}\leq 1,  2<q<\infty$ therefore gives the energy identity.
	
{\bf Case 2:} Suppose that  $\Pi\in L^p(0,T;L^q(\mathbb{R}^{3}))$ with $\f{1}{p}+\f{3}{q}\leq 2, \f{3}{2}\leq q<2$.

 The interpolation helps us to get, for \(q\leq2\),
\[
  \|\Pi\|_{L^2(\mathbb{R}^3)}
  \le C\,
  \|\Pi\|_{L^q(\mathbb{R}^3)}^{\frac{q}{2(3-q)}}
  \|\Pi\|_{L^3(\mathbb{R}^3)}^{\frac{6-3q}{2(3-q)}} .
\]
Time integration yields that
% The manuscript omits ds on the left; it is supplied for readability.
% The first exponent on the right is written as 2q/(3-q).
\[
  \int_0^T \|\Pi\|_{L^2(\mathbb{R}^3)}^2\,ds
  \le C \int_0^T
    \|\Pi\|_{L^q(\mathbb{R}^3)}^{\frac{2q}{3-q}}
    \|\Pi\|_{L^3(\mathbb{R}^3)}^{\frac{3(2-q)}{3-q}}\,ds ,
\]
which together with the H\"older inequality leads to
\[
  \int_0^T \|\Pi\|_{L^2(\mathbb{R}^3)}^2\,ds
  \le C
  \left(\int_0^T
    \|\Pi\|_{L^q(\mathbb{R}^3)}^{\frac{2q}{2q-3}}\,ds
  \right)^{\frac{2q-3}{3-q}}
  \left(\int_0^T \|\Pi\|_{L^3(\mathbb{R}^3)}\,ds
  \right)^{\frac{3(2-q)}{3-q}}.
\]
We derive from the pressure equation \eqref{pressureeq} and elliptic estimate that
\[
  \|\Pi\|_{L^3(\mathbb{R}^3)}
  \le C\,\|u\|_{L^6(\mathbb{R}^3)}^2 ,
\]
which yields that
\[
  \int_0^T \|\Pi\|_{L^3(\mathbb{R}^3)}\,ds
  \le C\int_0^T \|u\|_{L^6(\mathbb{R}^3)}^2\,ds \le C .
\]
As a consequence, we discover that
\[
  \int_0^T \|\Pi\|_{L^2(\mathbb{R}^3)}^2\,ds
  \le C
  \left(\int_0^T
    \|\Pi\|_{L^q(\mathbb{R}^3)}^{\frac{2q}{2q-3}}\,ds
  \right)^{\frac{2q-3}{3-q}} .
\]

{\bf Case 3:} Assume $\nabla\Pi\in L^{p}(0,T;L^{q}(\mathbb{R}^{3})),~ \text{with } \f{1}{p}+\f{3}{q}\leq 3,\ \ 1\leq  q\leq \frac{6}{5}$.

There exist two steps to show this case.
First, by means of Tartar's regularity $u\in L^{1}(0,T;L^{\infty}(\mathbb{R}^{3}))$ and $u\in L^{2}(0,T;L^{6}(\mathbb{R}^{3}))$, the authors proved that $u\in L^{\f{r}{r-3}}(0,T;L^{r}(\mathbb{R}^{3}))$ with $6\leq r\leq \infty$. At this stage, we complete the proof by   \eqref{dual} in Proposition  \ref{pro1}.

Owing to $u\in L^{2}(0,T;L^{6}(\mathbb{R}^{3}))$, it suffices to show that $\nabla \Pi\in L^{2}(0,T;L^{\f65}(\mathbb{R}^{3}))$. We will prove that $\nabla\Pi\in L^{p}(0,T;L^{q}(\mathbb{R}^{3})) ~ \text{with } \f{1}{p}+\f{3}{q}\leq 3,\ \ 1\leq  q\leq \frac{6}{5}$  implies that $\nabla \Pi\in L^{2}(0,T;L^{\f65}(\mathbb{R}^{3}))$. Indeed, it follows from
elliptic estimate that
\be\label{3.33}\ba
\|\nabla\Pi\|_{L^1(0,T;L^{3/2}(\mathbb{R}^{3}))}
 \leq
 C\|(u\cdot\nabla)u\|_{L^1(0,T;L^{3/2}(\mathbb{R}^{3}))}\le C\|u\|_{L^2(0,T;L^6(\mathbb{R}^{3}))}\|\nabla u\|_{L^2(0,T;L^2(\mathbb{R}^{3}))}.
\ea\ee
We deduce from the interpolation inequality that
\[
  \|\nabla\Pi\|_{L^{6/5}(\mathbb{R}^3)}
  \le
  \|\nabla\Pi\|_{L^q(\mathbb{R}^3)}^{\frac{q}{6-4q}}
  \|\nabla\Pi\|_{L^{3/2}(\mathbb{R}^3)}^{\frac{6-5q}{6-4q}} .
\]
Performing a time integration, we obtain
\[
\begin{aligned}
  \int_0^T \|\nabla\Pi\|_{L^{6/5}(\mathbb{R}^3)}^2\,dt
  &\le \int_0^T
    \|\nabla\Pi\|_{L^q(\mathbb{R}^3)}^{\frac{q}{3-2q}}
    \|\nabla\Pi\|_{L^{3/2}(\mathbb{R}^3)}^{\frac{6-5q}{3-2q}}\,dt\\
  &\le
    \left(\int_0^T
      \|\nabla\Pi\|_{L^q(\mathbb{R}^3)}^{\frac{q}{3q-3}}\,dt
    \right)^{\frac{3q-3}{3-2q}}
    \left(\int_0^T
      \|\nabla\Pi\|_{L^{3/2}(\mathbb{R}^3)}\,dt
    \right)^{\frac{6-5q}{3-2q}} .
\end{aligned}
\]
The Calder\'on--Zygmund theorem ensures that
\[
\begin{aligned}
  \|\nabla\Pi\|_{L^1(0,T;\,L^{3/2}(\mathbb{R}^3))}
  &\le C\,\|u\cdot\nabla u\|_{L^1(0,T;\,L^{3/2}(\mathbb{R}^3))}\\
  &\le C\,\|u\|_{L^2(0,T;\,L^6(\mathbb{R}^3))}
          \|\nabla u\|_{L^2(0,T;\,L^2(\mathbb{R}^3))},
\end{aligned}
\]
which turns out that
% The upper limit on the left is written as 2 (the right side has T).
\[
  \int_0^2 \|\nabla\Pi\|_{L^{6/5}(\mathbb{R}^3)}^2\,dt
  \le C
  \left(\int_0^T
    \|\nabla\Pi\|_{L^q(\mathbb{R}^3)}^{\frac{q}{3q-3}}\,dt
  \right)^{\frac{3q-3}{3-2q}} .
\]
Thus the assumption $\nabla \Pi\in L^{p}(0,T;L^{q}(\mathbb{R}^{3}))~ \text{with } \f{1}{p}+\f{3}{q}\leq 3,\ \ 1\leq  q\leq \frac{6}{5}$ gives $\nabla \Pi \in L^2(0,T;L^{\f{6}{5}}(\mathbb{R}^{3}))$. Together with $u\in L^2(0,T;L^6(\mathbb{R}^{3}))$,  at $q=1$ the assumption gives $p=\infty$; at $q=6/5$ it gives $p\ge2$, this verifies the dual integrability conditions in Proposition \ref{pro1}. Hence, the proof of this case is completed.

{\bf Case 4:} Assume $\nabla\Pi\in L^{p}(0,T;L^{q}(\mathbb{R}^{3})), ~~\text{with }~ \f{2}{p}+\f{3}{q}\leq \frac{7}{2}~ \text{and} ~\frac{6}{5}\leq  q\leq 2$.

For every    $2\leq s\leq6$  satisfying $\f{2}{r}+\f{3}{s}=\f{3}{2}$, by H\"{o}lder'  inequality,  Sobolev's inequality and Young's inequality, there holds
\be\label{sampleinterplation}\ba
\|u\|_{L^{r } (0,T;L^{s }(\mathbb{R}^{3}))}
&\leq C\|u\|_{L^{\infty   }(0,T;L^{  2  }( \mathbb{R}^{3}) ) }^{\f{3}{s}-\f{1}{2}}   \|  u\|_{L^{2 }(0,T;L^{6 }(\mathbb{R}^{3}))}^{\f{3}{2}-\f{3}{s}}\\
&\leq C\|u\|_{L^{\infty   }(0,T;L^{  2 }( \mathbb{R}^{3}) ) }^{\f{3}{s}-\f{1}{2}}   \|\nabla u\|_{L^{2 }(0,T;L^{2 }(\mathbb{R}^{3}))}^{\f{3}{2}-\f{3}{s}}.
\ea\ee
In particular, $(p,q)=(1,2)$ uses only $u\in L^\infty(0,T;L^2(\mathbb{R}^{3}))$. Proposition \ref{pro1} now gives the energy identity in the remaining case.
\end{proof}

		\section*{Acknowledgements}

 Wang was partially supported by the
National Natural Science Foundation of China under grant (No. 11971446 and No. 12071113), sponsored
by Natural Science Foundation of Henan (No. 232300421077) and by Fundamental Research Fund of
Zhengzhou University of Light Industry (No. 23XJCYJ078). Wei was partially supported by the National Natural Science Foundation of China under grant (No. 11601423 and No. 12271433).  Ye was partially sponsored by the Training Plan for Young Backbone Teachers in Colleges and Universities of Henan Province (No. 2024GGJS022).

\section*{Data  availability}
No new data were created or analysed during this study. Data sharing is not applicable
to this article.

\section*{Declarations}

 The authors declare that they have no conflict of interest.


\begin{thebibliography}{00}
 




\bibitem{[Barker]}
T.~Barker.
Higher integrability and the number of singular points for the Navier--Stokes
equations with a scale-invariant bound.
\emph{Proc. Amer. Math. Soc. Ser. B} \textbf{11} (2024),~\mbox{436--451}.
% https://doi.org/10.1090/bproc/193 | Preprint: arXiv:2111.14776.

\bibitem{[BW]}
T.~Barker and W.~Wang.
Estimates of the singular set for the Navier--Stokes equations with
supercritical assumptions on the pressure.
\emph{J. Differential Equations} \textbf{365} (2023),~\mbox{379--407}.

%\bibitem{[BB]}
%H.~Beir\~ao da Veiga and L.~C.~Berselli.
%On the regularizing effect of the vorticity direction in incompressible viscous flows.
%\emph{Differential Integral Equations} \textbf{15} (2002),~\mbox{345--356}.

\bibitem{[BY2]}
H.~Beir\~ao da Veiga and J.~Yang.
On the energy equality for solutions to Newtonian and non-Newtonian fluids.
\emph{Nonlinear Anal.} \textbf{185} (2019),~\mbox{388--402}.

\bibitem{[BY]}
H.~Beir\~ao da Veiga and J.~Yang.
On the Shinbrot's criteria for energy equality to Newtonian fluids:
a simplified proof, and an extension of the range of application.
\emph{Nonlinear Anal.} \textbf{196} (2020),~Art.~111809.
% 4 pp.

%\bibitem{[BY2021]}
%H.~Beir\~ao da Veiga and J.~Yang.
%On mixed pressure-velocity regularity criteria to the Navier--Stokes equations in Lorentz spaces.
%\emph{Chin. Ann. Math. Ser. B} \textbf{42} (2021),~\mbox{1--16}.

%\bibitem{[BY2022]}
%H.~Beir\~ao da Veiga and J.~Yang.
%On mixed pressure-velocity regularity criteria to the Navier--Stokes equations
%in Lorentz spaces, Part II: the non-slip boundary value problem.
%\emph{Chin. Ann. Math. Ser. B} \textbf{43} (2022),~\mbox{51--58}.

\bibitem{[BY25]}
H.~Beir\~ao da Veiga and J.~Yang.
On the energy equality for the evolution Navier--Stokes equations.
\emph{St. Petersburg Math. J.} \textbf{36} (2025),~\mbox{285--296}.
Original edition: \emph{Algebra i Analiz} \textbf{36} (2024),~\mbox{5--21}.
% Both editions: no. 3. English edition: Zbl 1576.35161.
% https://doi.org/10.1090/spmj/1859

\bibitem{[BY24]}
H.~Beir\~ao da Veiga and J.~Yang.
The relations between H\"older continuity assumptions on the direction of
vorticity and energy equality.
\emph{J. Geom. Anal.} \textbf{35} (2025),~Art.~15.
% No. 1, 14 pp.

\bibitem{[BL]}
J.~Bergh and J.~L\"ofstr\"om.
\emph{Interpolation Spaces}.
Springer-Verlag, Berlin, 1976.

\bibitem{[Berselli]}
L.~C.~Berselli.
Energy conservation for weak solutions of incompressible fluid equations:
the H\"older case and connections with Onsager's conjecture.
\emph{J. Differential Equations} \textbf{368} (2023),~\mbox{350--375}.

\bibitem{[BC]}
L.~C.~Berselli and E.~Chiodaroli.
On the energy equality for the 3D Navier--Stokes equations.
\emph{Nonlinear Anal.} \textbf{192} (2020),~Art.~111704.
% 24 pp.

\bibitem{[BCS]}
L.~C.~Berselli, E.~Chiodaroli and R.~Sannipoli.
Energy conservation for 3D Euler and Navier--Stokes equations in a bounded
domain: applications to Beltrami flows.
\emph{J. Nonlinear Sci.} \textbf{35} (2025),~Art.~10.
% No. 1, 30 pp.

\bibitem{[BG]}
L.~C.~Berselli and G.~P.~Galdi.
Regularity criteria involving the pressure for the weak solutions to the
Navier--Stokes equations.
\emph{Proc. Amer. Math. Soc.} \textbf{130} (2002),~\mbox{3585--3595}.

\bibitem{[BKR]}
L.~C.~Berselli, A.~Kaltenbach and M.~R\r{u}\v{z}i\v{c}ka.
Energy conservation for weak solutions of incompressible Newtonian fluid
equations in H\"older spaces with Dirichlet boundary conditions in the half-space.
\emph{Math. Ann.} \textbf{391} (2025),~\mbox{5911--5940}.
% No. 4. https://doi.org/10.1007/s00208-024-03065-7

%\bibitem{[CT]}
%C.~Cao and E.~S.~Titi.
%Global regularity criterion for the 3D Navier--Stokes equations involving
%one entry of the velocity gradient tensor.
%\emph{Arch. Ration. Mech. Anal.} \textbf{202} (2011),~\mbox{919--932}.

\bibitem{[CCFS]}
A.~Cheskidov, P.~Constantin, S.~Friedlander and R.~Shvydkoy.
Energy conservation and Onsager's conjecture for the Euler equations.
\emph{Nonlinearity} \textbf{21} (2008),~\mbox{1233--1252}.

\bibitem{[CL]}
A.~Cheskidov and X.~Luo.
Energy equality for the Navier--Stokes equations in weak-in-time Onsager spaces.
\emph{Nonlinearity} \textbf{33} (2020),~\mbox{1388--1403}.

\bibitem{[CET]}
P.~Constantin, W.~E and E.~S.~Titi.
Onsager's conjecture on the energy conservation for solutions of Euler's equation.
\emph{Comm. Math. Phys.} \textbf{165} (1994),~\mbox{207--209}.

\bibitem{[DLS09]}
C.~De Lellis and L.~Sz\'ekelyhidi Jr.
The Euler equations as a differential inclusion.
\emph{Ann. of Math.} \textbf{170} (2009),~\mbox{1417--1436}.

\bibitem{[DLS13]}
C.~De Lellis and L.~Sz\'ekelyhidi Jr.
Dissipative continuous Euler flows.
\emph{Invent. Math.} \textbf{193} (2013),~\mbox{377--407}.

\bibitem{[DW]}
J.~Demmel and E.~Wiedemann.
Energy rigidity and weak--strong uniqueness for the 2D anisotropic
Navier--Stokes equations.
\href{https://arxiv.org/abs/2608.19931}{arXiv:2608.19931} (2026).
\bibitem{[DL]} R. J. DiPerna   and P. L. Lions, Ordinary differential equations, transport theory
and Sobolev spaces.\emph{Invent. Math.} \textbf{98} (1989),~\mbox{511-547}.

 

\bibitem{[Duoandikoetxea]}
J.~Duoandikoetxea.
\emph{Fourier Analysis}.
American Mathematical Society, Providence, RI, 2001.

\bibitem{[Eyink]}
G.~Eyink.
Onsager's `ideal turbulence' theory.
\emph{J. Fluid Mech.} \textbf{988} (2024),~Art.~P1.
% https://doi.org/10.1017/jfm.2024.415

\bibitem{[Galdi]}
G.~P.~Galdi.
An introduction to the Navier--Stokes initial-boundary value problem.
In \emph{Fundamental Directions in Mathematical Fluid Mechanics},
Adv. Math. Fluid Mech., Birkh\"auser, Basel, 2000, pp.~\mbox{1--70}.

\bibitem{[Galdi1]}
G.~P.~Galdi.
On the energy equality for distributional solutions to Navier--Stokes equations.
\emph{Proc. Amer. Math. Soc.} \textbf{147} (2019),~\mbox{785--792}.

\bibitem{[GKN]}
V.~Giri, H.~Kwon and M.~Novack.
The $L^3$-based strong Onsager theorem.
\emph{Ann. of Math.} \textbf{204} (2026),~\mbox{265--421}.
% No. 1.

\bibitem{[GR]}
V.~Giri and R.-O.~Radu.
The Onsager conjecture in 2D: a Newton--Nash iteration.
\emph{Invent. Math.} \textbf{238} (2024),~\mbox{691--768}.
% https://doi.org/10.1007/s00222-024-01291-z

%\bibitem{[GG10]}
%Z.~Gruji\'c and R.~Guberovi\'c.
%Localization of analytic regularity criteria on the vorticity and balance between
%the vorticity magnitude and coherence of the vorticity direction in the 3D NSE.
%\emph{Comm. Math. Phys.} \textbf{298} (2010),~\mbox{407--418}.

\bibitem{[GKT]}
S.~Gustafson, K.~Kang and T.-P.~Tsai.
Regularity criteria for suitable weak solutions of the Navier--Stokes equations
near the boundary.
\emph{J. Differential Equations} \textbf{226} (2006),~\mbox{594--618}.

\bibitem{[Hopf]}
E.~Hopf.
\"Uber die Anfangswertaufgabe f\"ur die hydrodynamischen Grundgleichungen.
\emph{Math. Nachr.} \textbf{4} (1950),~\mbox{213--231}.

\bibitem{[Isett]}
P.~Isett.
A proof of Onsager's conjecture.
\emph{Ann. of Math.} \textbf{188} (2018),~\mbox{871--963}.

%\bibitem{[KT]}
%H.~Kozono and Y.~Taniuchi.
%Bilinear estimates in BMO and the Navier--Stokes equations.
%\emph{Math. Z.} \textbf{235} (2000),~\mbox{173--194}.

\bibitem{[Kukavica]}
I.~Kukavica.
Role of the pressure for validity of the energy equality for solutions of
the Navier--Stokes equation.
\emph{J. Dynam. Differential Equations} \textbf{18} (2006),~\mbox{461--482}.

%\bibitem{[Kukavica0]}
%I.~Kukavica and M.~Ziane.
%Navier--Stokes equations with regularity in one direction.
%\emph{J. Math. Phys.} \textbf{48} (2007),~Art.~065203.
% https://doi.org/10.1063/1.2395919

\bibitem{[Leray1]}
J.~Leray.
Sur le mouvement d'un liquide visqueux emplissant l'espace.
\emph{Acta Math.} \textbf{63} (1934),~\mbox{193--248}.

\bibitem{[LS]}
T.~M.~Leslie and R.~Shvydkoy.
Conditions implying energy equality for weak solutions of the Navier--Stokes equations.
\emph{SIAM J. Math. Anal.} \textbf{50} (2018),~\mbox{870--890}.

 

\bibitem{[Lions1]}
J.-L.~Lions.
Sur la r\'egularit\'e et l'unicit\'e des solutions turbulentes des
\'equations de Navier--Stokes.
\emph{Rend. Sem. Mat. Univ. Padova} \textbf{30} (1960),~\mbox{16--23}.
 \bibitem{[Lions]}
  P. L. Lions, Mathematical topics in fluid mechanics. Vol. 2. Compressible models. Oxford Lecture  Series in Mathematics and its Applications, 10. Oxford Science Publications. The Clarendon Press,
 Oxford University Press, New York, 1998.
\bibitem{[Shinbrot]}
M.~Shinbrot.
The energy equation for the Navier--Stokes system.
\emph{SIAM J. Math. Anal.} \textbf{5} (1974),~\mbox{948--954}.

\bibitem{[Shvydkoy]}
R.~Shvydkoy.
A geometric condition implying an energy equality for solutions of the
3D Navier--Stokes equation.
\emph{J. Dynam. Differential Equations} \textbf{21} (2009),~\mbox{117--125}.

\bibitem{[Taniuchi]}
Y.~Taniuchi.
On generalized energy equality of the Navier--Stokes equations.
\emph{Manuscripta Math.} \textbf{94} (1997),~\mbox{365--384}.
% No. 1.

\bibitem{[WWWZ]}
Y.~Wang, W.~Wei, G.~Wu and Y.~Ye.
On space-time derivative estimates for the magnetohydrodynamic equations.
\href{https://arxiv.org/abs/2609.12901}{arXiv:2609.12901} (2026).

\bibitem{[WWY]}
Y.~Wang, W.~Wei and Y.~Ye.
On higher integrability and differentiability of solutions to the
Navier--Stokes equations under the supercritical regularity.
% TODO: Add the publication details or preprint identifier when available.

\bibitem{[WW]}
Y.~Wang and G.~Wu.
Fractal dimension of potential singular points set in the Navier--Stokes
equations under supercritical regularity.
\emph{Proc. Roy. Soc. Edinburgh Sect. A} \textbf{154} (2024),~\mbox{727--745}.

\bibitem{[WYY]}
Y.~Wang, J.~Yang and Y.~Ye.
Energy equality criteria in the Navier--Stokes equations involving the pressure.
\emph{J. Math. Fluid Mech.} \textbf{27} (2025),~Art.~14.

%\bibitem{[WY]}
%Y.~Wang and Y.~Ye.
%A general sufficient criterion for energy conservation in the Navier--Stokes system.
%\emph{Math. Methods Appl. Sci.} \textbf{46} (2023),~\mbox{9268--9285}.
% No. 8.

 
\bibitem{[WWYc]} Y. Wang, W. Wei, Y. Ye.
On energy equality of weak solutions of the compressiable Navier-Stokes equations via the density.

 \bibitem{[WWYm]}Y. Ye, P. Wang, Y. Wang,.
 Energy
identity of weak solutions in the MHD equations  via the pressure.
 \bibitem{[Wu]}F. Wu. Energy rigidity for the two-dimensional anisotropic
Magnetohydrodynamic equations. To appear in \emph{J. Math. Fluid Mech.}, 2026.

\bibitem{[Yu2]}
C.~Yu.
Energy conservation for the weak solutions of the compressible Navier--Stokes equations.
\emph{Arch. Ration. Mech. Anal.} \textbf{225} (2017),~\mbox{1073--1087}.

\bibitem{[Zhang]}
Z.~Zhang.
Remarks on the energy equality for the non-Newtonian fluids.
\emph{J. Math. Anal. Appl.} \textbf{480} (2019),~Art.~123443.
% No. 2, 9 pp. https://doi.org/10.1016/j.jmaa.2019.123443

\bibitem{[Zhou1]}
Y.~Zhou.
Regularity criteria in terms of pressure for the 3-D Navier--Stokes equations
in a generic domain.
\emph{Math. Ann.} \textbf{328} (2004),~\mbox{173--192}.

%\bibitem{[Zhou2]}
%Y.~Zhou.
%On regularity criteria in terms of pressure for the Navier--Stokes equations
%in $\mathbb{R}^3$.
%\emph{Proc. Amer. Math. Soc.} \textbf{134} (2006),~\mbox{149--156}.

\bibitem{[Zhou3]}
Y.~Zhou.
On a regularity criterion in terms of the gradient of pressure for the
Navier--Stokes equations in $\mathbb{R}^n$.
\emph{Z. Angew. Math. Phys.} \textbf{57} (2006),~\mbox{384--392}.

\end{thebibliography}
	\end{document}